\documentclass[reqno,10pt]{amsart}

\usepackage{a4wide}
\usepackage{color}
\usepackage[T2A]{fontenc}
\usepackage[utf8]{inputenc}
\usepackage[english]{babel}
\numberwithin{equation}{section}

\usepackage{amsmath, amsfonts, amssymb, amsthm, mathtools, bm, bbm, esint, mathrsfs, nccmath, upgreek}
\usepackage[backend=biber,style=numeric-comp,sortcites,giveninits,doi=false,isbn=false,url=false,eprint=false, maxbibnames=99]{biblatex}

\renewbibmacro*{volume+number+eid}{%
  \printfield{volume}%
  \setunit*{\adddot}%
  \printfield{number}}

\renewbibmacro*{note+pages}{%
  \printfield{note}%
  \setunit{\bibpagespunct}%
  \printfield{pages}%
  \setunit{\bibpagespunct}%
  \printfield{eid}%
  \newunit}

 \usepackage{relsize}

\usepackage[colorlinks,citecolor=blue,linkcolor=red]{hyperref}
\usepackage[noabbrev,capitalise,nameinlink]{cleveref}
\hypersetup{colorlinks={true},linkcolor={red},citecolor=blue}
\usepackage{csquotes}

\crefname{theo}{Theorem}{Theorems}
\crefname{lem}{Lemma}{Lemmas}
\crefname{prop}{Proposition}{Propositions}
\crefname{cor}{Corollary}{Corollaries}
\crefname{defi}{Definition}{Definitions}
\crefname{rem}{Remark}{Remarks}
\crefname{ques}{Question}{Questions}
\crefname{conj}{Conjecture}{Conjectures}

\AddToHook{env/lem/begin}{\crefalias{theo}{lem}}
\AddToHook{env/prop/begin}{\crefalias{theo}{prop}}
\AddToHook{env/cor/begin}{\crefalias{theo}{cor}}
\AddToHook{env/defi/begin}{\crefalias{theo}{defi}}
\AddToHook{env/rem/begin}{\crefalias{theo}{rem}}
\AddToHook{env/ques/begin}{\crefalias{theo}{ques}}
\AddToHook{env/conj/begin}{\crefalias{theo}{conj}}

\makeatletter
\newcommand{\bg}{\bBigg@{0.5}}
\newcommand{\biggg}{\bBigg@{3}}
\newcommand{\Biggg}{\bBigg@{3.5}}
\newcommand{\bigggg}{\bBigg@{4}}

\makeatother

\usepackage{graphicx}
\usepackage{resmes}

\AtBeginBibliography{\footnotesize\sloppy}

\DeclareNameAlias{author}{family-given}

\theoremstyle{plain}
\newtheorem{theo}{Theorem}[section]
\newtheorem{lem}[theo]{Lemma}
\newtheorem{prop}[theo]{Proposition}

\theoremstyle{definition}
\newtheorem{defi}[theo]{Definition}
\newtheorem{rem}[theo]{Remark}

\newcommand{\limi}{\varliminf}

\newcommand{\D}{\mathrm{d}}

\newcommand{\R}{\mathbb{R}}

\newcommand{\1}{\mathbbm{1}}

\newcommand{\Nat}{\mathbb{N}}

\newcommand{\zero}{\mathrm{o}}

\newcommand{\Cont}{\mathrm{C}}

\newcommand{\m}{\mathsf{m}}
\newcommand{\n}{\mathsf{n}}

\newcommand{\NDP}{\mathrm{ND}}

\newcommand{\DP}{\mathrm{D}}

\newcommand{\Cl}{\mathrm{cl}}
\newcommand{\B}{\mathrm{B}}

\makeatletter
\let\save@mathaccent\mathaccent
\newcommand*\if@single[3]{%
  \setbox0\hbox{${\mathaccent"0362{#1}}^H$}%
  \setbox2\hbox{${\mathaccent"0362{\kern0pt#1}}^H$}%
  \ifdim\ht0=\ht2 #3\else #2\fi
  }
\newcommand*\rel@kern[1]{\kern#1\dimexpr\macc@kerna}
\newcommand*\widebar[1]{\@ifnextchar^{{\wide@bar{#1}{0}}}{\wide@bar{#1}{1}}}
\newcommand*\wide@bar[2]{\if@single{#1}{\wide@bar@{#1}{#2}{1}}{\wide@bar@{#1}{#2}{2}}}
\newcommand*\wide@bar@[3]{%
  \begingroup
  \def\mathaccent##1##2{%
    \let\mathaccent\save@mathaccent
    \if#32 \let\macc@nucleus\first@char \fi
    \setbox\z@\hbox{$\macc@style{\macc@nucleus}_{}$}%
    \setbox\tw@\hbox{$\macc@style{\macc@nucleus}{}_{}$}%
    \dimen@\wd\tw@
    \advance\dimen@-\wd\z@
    \divide\dimen@ 3
    \@tempdima\wd\tw@
    \advance\@tempdima-\scriptspace
    \divide\@tempdima 10
    \advance\dimen@-\@tempdima
    \ifdim\dimen@>\z@ \dimen@0pt\fi
    \rel@kern{0.6}\kern-\dimen@
    \if#31
      \overline{\rel@kern{-0.6}\kern\dimen@\macc@nucleus\rel@kern{0.4}\kern\dimen@}%
      \advance\dimen@0.4\dimexpr\macc@kerna
      \let\final@kern#2%
      \ifdim\dimen@<\z@ \let\final@kern1\fi
      \if\final@kern1 \kern-\dimen@\fi
    \else
      \overline{\rel@kern{-0.6}\kern\dimen@#1}%
    \fi
  }%
  \macc@depth\@ne
  \let\math@bgroup\@empty \let\math@egroup\macc@set@skewchar
  \mathsurround\z@ \frozen@everymath{\mathgroup\macc@group\relax}%
  \macc@set@skewchar\relax
  \let\mathaccentV\macc@nested@a
  \if#31
    \macc@nested@a\relax111{#1}%
  \else
    \def\gobble@till@marker##1\endmarker{}%
    \futurelet\first@char\gobble@till@marker#1\endmarker
    \ifcat\noexpand\first@char A\else
      \def\first@char{}%
    \fi
    \macc@nested@a\relax111{\first@char}%
  \fi
  \endgroup
}
\makeatother



\title[A causal version of the Alberti theorem]{On a causal version of the Alberti theorem}

\author[R. D. Oleinik]{Roman D. Oleinik}

\address{{International School for Advanced Studies, Trieste, Italy}
}

\email{oleinik.r@phystech.edu}

\usepackage{tcolorbox}
\begin{document}
\begin{abstract}
As our main outcome, we establish a Minkowski counterpart of the famous Alberti theorem on Luzin-type representation of covector fields. More specifically, we prove the following: given a bounded domain in a Minkowski space, any Lebesgue measurable causal covector field over the domain agrees with the differential of a causal continuously differentiable function on the domain outside of a set of arbitrarily small Lebesgue measure.
\end{abstract}
\maketitle
\allowdisplaybreaks

\tableofcontents

\newpage
\section{Introduction}\label{ss:Intr}
It is well known that by no means every continuous vector field over a given domain in a Euclidean space admits a potential, i.e., agrees everywhere with the gradient of a $\Cont^1$-smooth function defined on the domain. More precisely, whenever the domain is simply connected, the only obstacle for a $\Cont^1$-smooth vector field over the domain to be potential is encoded in its curl, that is, the field is potential if and only if the curl vanishes everywhere. The same remains true also for continuous vector fields provided that we understand the curl in the distributional sense. Switching to the (completely equivalent) dual language of differentials, instead of gradients, which will be slightly more convenient for our further exposition, we arrive at the following conclusion: given a simply connected domain in a Euclidean space (or even in a smooth manifold), a continuous covector field over the domain agrees everywhere with the differential of a $\Cont^1$-smooth function defined on the domain if and only if its distributional exterior derivative vanishes everywhere. In spite of all this, however, in his seminal paper \cite{A91}, G. Alberti established one remarkable result that might seem rather counterintuitive in this regard. Its full form is given in \cite[Theorem 1]{A91}, but for our needs it suffices to look at the following version.
\begin{theo}\label{theo:AlbTh}
    Let $D\in \Nat$, let $O\subseteq \R^D$ be a bounded domain, let $\omega\colon O\to \R^D$ be an $\mathcal{L}^D$-measurable covector field, let $\epsilon\in (0,1)$. Then there exist a compact set $K\subseteq O$ with
    \begin{equation}
        \mathcal{L}^D(K)\geq (1-\epsilon)\mathcal{L}^D(O)
    \end{equation}
    and a $\Cont^1$-smooth function $u\colon O\to \R$ such that
    \begin{equation}
        \D_x u=\omega_x\qquad \text{for any $x\in K$}.
    \end{equation}
\end{theo}
\noindent Here and further, given $D\in \Nat$, by $\R^D$, we mean the $D$-dimensional real coordinate space and, by $\mathcal{L}^D$, we mean the $D$-dimensional Lebesgue measure on $\R^D$. Thus, in other words, once we give up the requirement of the coincidence everywhere and replace it with that of the coincidence merely on a piece of the domain of arbitrarily large relative measure, the desired Luzin-type representation becomes feasible regardless of any properties of the initial field. It is also worth noting additionally that the provided statement can be properly transferred (via suitable charts) to the setting of smooth manifolds (and smooth measures thereon) as well. Having become folklore, the result under consideration has been generalized multiple times over the last decades, from various perspectives; for some notable examples, we refer the reader to \cite{MP08,F12, HM13, D15, MS19,DMM25}.

Let us now step away from the Alberti theorem as such for a moment and make the following straightforward yet rather crucial observation: in the formulation of \cref{theo:AlbTh}, at those points where the differential of the ``potential'' is not equal to the given field, the value of the differential is a priori allowed to be oriented in an arbitrary direction in the corresponding ``cotangent space''. In essence, this reflects our initial choice to deal on our space with the entire collection of all $\Cont^1$-smooth functions, which, in turn, is importantly not subordinate to any ``directional constraints''; and one could fairly say that this circumstance stems from the fact that we consider smooth manifolds in their bare form. A completely different situation, though, arises already in the so-called causal setting, i.e., the setting of smooth manifolds equipped with a distinguished distribution of convex cones (whose elements are typically called causal vectors) in the tangent bundle; for comprehensive sources on this subject, we refer the reader to \cite{M19.1,M19.2}. As a clarification, especially for the inexperienced reader, such ``cone-structures'' emerge canonically (and perhaps primarily) on (time-oriented) Lorentzian manifolds through considering the cones made of all the vectors (in the tangent space at every point) that are causal with respect to the relevant pseudo-Riemannian tensor; the cone of causal vectors in this specific situation is stipulated to consist of all future timelike vectors and all future lightlike vectors, sometimes completed moreover with the zero vector. And in the same way as Euclidean spaces serve as model examples of Riemannian manifolds, model examples of Lorentzian manifolds are represented by Minkowski spaces. So, in order to keep things simple in the introduction, we shall speak here only about Minkowski spaces and their causality structures (expressed via the standard one-sided closed cones around the ``time axis''), since all the necessary effects are in place already in this case. Thus, returning to our initial line of thought, within the selected framework of Minkowski spaces, we have a distinguished family of directions in the ``tangent space'' closely related to the intrinsic geometry of the space. Therefore, instead of working with all $\Cont^1$-smooth functions on a Minkowski space, it is much more natural, from various perspectives, to stick only to $\Cont^1$-smooth functions that are causal, i.e., those whose gradient is everywhere causal. Equivalently and more in line with the previously adopted language, the causal $\Cont^1$-smooth functions can be described as those $\Cont^1$-smooth functions whose differential belongs everywhere to the so-called dual causal cone in the ``cotangent space'', which is given by those linear functionals on the tangent space that are nonnegative on the respective causal cone. And this modification, as should become clear from the sequel, may change the situation drastically in various respects.

With all the above having been said, it seems quite meaningful to pose the following question, which forms the core of our manuscript and is rooted precisely in the Alberti theorem as stated in \cref{theo:AlbTh}. Namely, if we start with a measurable causal covector field, i.e., a field taking values in the dual causal cone everywhere, over a bounded domain in a Minkowski space, can we find a causal $\Cont^1$-smooth function defined on the domain whose differential agrees with this field on a piece of the domain of arbitrarily large relative measure? At this juncture, we should make a comment on why the original Alberti theorem does not imply immediately the suggested causal adaptation, even if we relax the formulation by allowing the necessary representation to be found on a smaller open subset of the initial set. And the answer lies exactly in the fact that the directional constraining set for the differentials of causal $\Cont^1$-smooth functions, i.e., the dual causal cone, possesses a nonempty boundary inevitably, as a result of which the given field may take values on this boundary. More explicitly, if one applies the Alberti theorem to the given field directly, there is no reason why the differential of the emerging ``potential'' should still lie in the dual causal cone at those points where it does not agree with the given field, even despite the fact that the differential happens to be continuous. In contrast, this issue clearly would not appear, at least with respect to the aforementioned relaxed formulation of the problem, if the given field was a priori assumed to belong to the interior of the dual causal cone. All this makes the question at hand far from trivial, at least at the surface level.

Our central result provides an affirmative answer exactly to the proposed question on the validity of the Minkowski analog of the Alberti theorem; the relevant statement is given below. In its most general form, though, beyond the case of Minkowski spaces, the corresponding result is presented in \cref{theo:GenCausAlb}.
\begin{theo}\label{theo:CausAlbTh}
    Let $d\in \Nat$, let $O\subseteq \R^{1,d}$ be a bounded domain, let $\omega\colon O\to \mathbb{R}^{1,d}$ be an $\mathcal{L}^{d+1}$-measurable causal covector field, let $\epsilon\in (0,1)$. Then there exist a compact set $K\subseteq O$ with
    \begin{equation}
        \mathcal{L}^{d+1}(K)\geq (1-\epsilon)\mathcal{L}^{d+1}(O)
    \end{equation}
    and a causal $\Cont^1$-smooth function $u\colon O\to \R$ such that
    \begin{equation}
        \D_x u=\omega_x\qquad \text{for any $x\in K$}.
    \end{equation}
\end{theo}
\noindent Here and further, given $d\in \Nat$, by $\R^{1,d}$, we mean the Minkowski space of the signature $(1,d)$.

Let us give a brief comment on our proof strategy for the theorem above. To this end, it is much more convenient to start with describing the original proof strategy of the Alberti theorem itself, which we prefer to translate to the dual language of differentials, instead of the language of gradients, for the reader's convenience. The key step there, which is contained in \cite[Lemma 7]{A91}, lies in constructing, for a given continuous covector field over a given bounded domain, an approximating function whose differential is uniformly close to the field on an arbitrarily large compact subset of the domain with an arbitrary precision. The corresponding construction, in turn, consists in summing up certain affine functions localized in properly chosen cubes via bump functions. The conclusion then follows by suitably iterating this procedure. In our situation, though, this approach does not work as it is, since a nonzero compactly supported $\Cont^1$-function on a nonempty open subset of a Minkowski space cannot in principle be causal everywhere (as can be easily checked), which of course would violate the causality of the approximants built as above. To resolve this, we start with a causal $\Cont^1$-smooth function whose differential approximates the given causal field shifted by a certain ``strictly causal'' term (which creates a necessary ``reserve of causality''), after which we take basically the same affine functions as above but, before localizing them, post-compose them with a specific rapidly oscillating smooth function and add them all to our reference function; this allows us to improve the approximation while reducing the ``strictly causal'' term and retaining the causality of the new function; this argument is encapsulated in \cref{lem:ApproxStep}. All the rest, accordingly, remains mostly unchanged at a conceptual level. Thus, although the proof itself closely follows the classical argument, it still requires a substantive adaptation tailored to the new framework.

\begin{rem}
    In our manuscript, we deal only with (open subsets of) coordinate spaces specifically and do not deal with (open subsets of) general smooth manifolds, as this leads to a much simpler exposition yet preserves all the core ideas. Nevertheless, we believe an interested reader will be able to transfer properly any part of the paper, under suitable additional assumptions accounting for the arising complications, to more general ambient spaces in any specific case.
\end{rem}

{\bf Acknowledgments.} The motivation for investigating the questions addressed in the current manuscript arose in the course of the author's joint research with his supervisor N. Gigli, who subsequently encouraged the writing of the present paper, for which the author is sincerely grateful. The author also greatly appreciates the help of his older brother I. D. Oleinik, who generously shared access to the AI assistant that provided valuable mathematical support at one stage of the work.

{\bf AI Declaration.} The underlying architecture of the proof of our central result, as presented in \cref{ss:MP}, originates from a line of reasoning initially proposed by ChatGPT (OpenAI, GPT-6 Astra) for the particular case of Minkowski spaces. The corresponding arguments were subsequently developed and generalized by the author to the form appearing in the current manuscript. During the revision process, ChatGPT (OpenAI, GPT-6.2 Sol) was used for checking the correctness of mathematical arguments and for shaping certain auxiliary statements, as well as for editorial assistance. The overall theoretical framework, together with the structure of the exposition, was devised by the author. The text of the manuscript itself was written entirely by the author, who takes full responsibility for its content.

\section{Preliminaries}
In this section, we introduce all the necessary terminology.

Throughout the manuscript, we adopt the following standard conventions: $\sup(\varnothing)=-\infty$ and $\inf(\varnothing)=+\infty$. 

By $\mathbb{Z}$, $\Nat$, $\Nat_0$, we will denote, respectively, the integers, the positive integers, the nonnegative integers. Also, by $\R$, $\R_{\geq 0}$, $\R_{>0}$, we will denote, respectively, the sets $(-\infty,+\infty)$, $[0,+\infty)$, $(0,+\infty)$.

Given $S\subseteq \R$, by $\1_S$, we will mean the indicator function of $S$.

Let $I\in \Nat_0$. By $\R^I$, we will denote the usual $I$-dimensional real coordinate space, which will be always assumed to be equipped with its usual topology. By $\Cl$, we will denote the corresponding closure operator. By $\zero_I$, we will denote the zero vector in $\R^I$. By $|\cdot|_{\mathrm{e}}$ and $\langle \cdot,\cdot\rangle_{\mathrm{e}}$, we will mean the standard Euclidean norm and scalar product on $\R^I$. By $\mathcal{L}^I$, we will mean the Lebesgue measure on $\R^I$.

Let $D\in \Nat$ be fixed in what follows.

Given $x\in \R^D$ and $\delta\in \R_{>0}$, we put
\begin{equation}
    \B(x,\delta)\coloneqq \Big\{x'\in \R^D\bigm| |x'-x|_{\mathrm{e}}\leq \delta\Big\}.
\end{equation}

Given $S\subseteq \R^D$, functions $S\to \R^D$ will henceforth be called fields; correspondingly, all the properties of such functions will be assumed to carry over to fields. Given $S\subseteq \R^D$, the value of a field $Z\colon S\to \R^D$ at $x\in S$ will be denoted by $Z_x$. All fields considered below will be understood as covector fields, in the sense of the language of smooth manifolds.

Let $O\subseteq \R^D$ be an open set. By $\Cont^1(O)$ and $\Cont^{\infty}(O)$, we will denote the collections of all functions $O\to \R$ that are, respectively, $\Cont^1$-smooth and $\Cont^{\infty}$-smooth. Also, by $\Cont^{\infty}_{\mathrm{c}}(O)$, we will denote the collection of all functions belonging to $\Cont^{\infty}(O)$ whose support is a compact subset of $O$; such functions will be always assumed to be extended to $\R^D$ by zero. Given $f\in \Cont^1(O)$, its differential, considered as a covector field over $O$, will be denoted by $\D f$, while its value at $x\in O$ will be denoted by $\D_x f$.

\begin{rem}
    Below we give necessary definitions related to cones within finite-dimensional vector spaces, as well as to so-called cone-structures, understood in the sense described in the introduction. As reference sources, we recommend that the reader consult \cite{M19.1, M19.2, BS18, G25}. At the same time, we prefer to slightly adjust some pieces of the terminology to improve our exposition.
\end{rem}

A set $C\subseteq \R^D$ will be called a cone if it holds that
\begin{equation}
\begin{gathered}
    \kappa_1\xi_1+\kappa_2\xi_2\in C\\
    \text{for any $\xi_1,\xi_2\in C$ and any $\kappa_1,\kappa_2\in \R_{>0}$}.
    \end{gathered}
\end{equation}
More accurately, such sets are typically called convex cones, yet we prefer a simpler term here. Let us note separately that the closure of a cone is also a cone.

Let $C\subseteq \R^D$ be a cone. By the dual cone of $C$, we will mean the set, which will be denoted by $C^*$, of all $\phi\in \R^D$ such that
\begin{equation}
    \langle \phi,\xi\rangle_{\mathrm{e}} \geq 0\qquad \text{for any $\xi\in C$};
\end{equation}
this set can be seen to form a cone and also a closed set, as well as to contain $\zero_D$.

Let $C\subseteq \R^D$ be a cone. The cone $C$ will be called degenerate if $C\subseteq \{\zero_D\}$. The cone $C$ will be called nondegenerate if it is not degenerate. The cone $C$ will be called regular if, for some $\phi\in \big(\R^D\backslash \{\zero_D\}\big)$, one has $\langle\phi,\xi\rangle_{\mathrm{e}}>0$ for any $\xi\in \big(\Cl(C)\backslash \{\zero_D\}\big)$.

\begin{rem}
    Let us notice that the closure of a regular cone contains no nontrivial vector subspaces.
\end{rem}

For what follows, let us fix an open set $O\subseteq \R^D$.

A set $\mathfrak{C}\subseteq O\times \R^D$ will be called a cone-structure over $O$ if it holds that
\begin{equation}
\begin{gathered}
    \text{the set $\mathfrak{C}_x\coloneqq \mathfrak{C}\cap \big(\{x\}\times \R^D\big)$ is a cone}\\
    \text{for any $x\in O$}.
    \end{gathered}
\end{equation}
Here and further, we identify the sets $\{x\}\times \R^D$, $x\in O$, with the space $\R^D$ in the natural way.

Let $\mathfrak{C}$ be a cone-structure over $O$. Given $S\subseteq O$, a field $\omega\colon S\to \R^D$ will be called $\mathfrak{C}$-causal if
\begin{equation}
    \omega_x\in \mathfrak{C}^*_x\qquad \text{for any $x\in S$}.
\end{equation}
A function $f\in \Cont^1(O)$ will be called $\mathfrak{C}$-causal if
\begin{equation}
    \text{the field $\D f$ is $\mathfrak{C}$-causal}.
\end{equation}

Let $\mathfrak{C}$ be a cone-structure over $O$. By $\DP(\mathfrak{C})$, we will denote the set of all $x\in O$ such that the cone $\mathfrak{C}_x$ is degenerate. We also put
\begin{equation}
    \NDP(\mathfrak{C})\coloneqq \big(O\backslash \DP(\mathfrak{C})\big)
\end{equation}
and
\begin{equation}
    \overline{\NDP}(\mathfrak{C})\coloneqq \Cl\big( \NDP(\mathfrak{C})
\big)\cap O.
\end{equation}

Let $\mathfrak{C}$ be a cone-structure over $O$. Given a property $\mathsf{P}$ of cones, the structure $\mathfrak{C}$ will be said to have pointwise-$\mathsf{P}$ if
\begin{equation}
    \text{the cone $\mathfrak{C}_x$ has $\mathsf{P}$ for any $x\in O$}.
\end{equation}
The structure $\mathfrak{C}$ will be called closed if the set $\mathfrak{C}\cup  \big(O\times \{\zero_D\}\big)$ is closed in $O\times \R^D$.

\begin{rem}\label{rem:ClCausAlbTh}
    We point out that the dual cone-structure (obviously understood as the union of all the dual cones of the pointwise cones of a given cone-structure) of a pointwise-degenerate cone-structure is nothing but the whole cotangent bundle over a given set, which, in particular, implies that any $\Cont^1$-smooth function on the set is causal with respect to the given structure. This observation is useful for us since it shows that the ``classical'' version of ``the Alberti problem'' can be viewed as a particular case of the ``causal'' version under the proposed definitions.
\end{rem}

\begin{rem}\label{rem:ClCStrUpS}
    In a certain strict sense, closed cone-structures correspond to upper semicontinuous multi-valued functions, because of which many authors reserve the same term for such structures; analogously, there is a notion of lower semicontinuous cone-structures, and these two are in a somewhat dual relation to each other, which can be made rigorously via \cite[Corollary 11.35(b)]{RW98}. For the details on these notions, we refer the reader to \cite[Section 2]{M19.2}.
\end{rem}

Let us fix the following useful fact.
\begin{prop}\label{prop:ClNDPClCStr}
    Let $\mathfrak{C}$ be a closed cone-structure. Then the set $\NDP(\mathfrak{C})$ is closed in $O$.
    \begin{proof}
        The statement is straightforward, so we omit the details.
    \end{proof}
\end{prop}

As announced in \cref{ss:Intr}, our results are applicable to Minkowski spaces, which should be considered as the main novelty of our work. At the same time, the relevant proof can in fact be extended to cover much more general cone-structures. Even though the corresponding central line of thought is mostly identical to the case of Minkowski spaces, we find it useful to highlight explicitly what ingredients are truly important for the outcome, so we prefer to provide the most general consideration further. Therefore, in the remaining part of the section, we list those properties of cone-structures that are necessary for the subsequent reasoning, in the form most suitable for our proofs. Notably, this is done in a way that encapsulates the case of pointwise-degenerate cone-structures and hence, as follows from \cref{rem:ClCausAlbTh}, the ``classical'' version of the Alberti theorem; this circumstance, however, requires us to formulate these properties in a somewhat cumbersome and unintuitive form. Nevertheless, as a more practical tool, there will also be provided much more transparent sufficient conditions on cone-structures guaranteeing the desired conclusion.

By a hyperbolic-norm-field over $O$, we will mean a function
    \begin{equation}
        \m\colon O\times \R^D\to \R\colon (x,\phi)\mapsto \m_x(\phi)
    \end{equation}
   satisfying the following properties:
    \begin{itemize}
        \item[$\rm a)$] it holds that
        \begin{equation}
        \begin{gathered}
            \m_x(\phi_1+\phi_2)\geq \m_x(\phi_1)+\m_x(\phi_2)\\
            \text{for any $x\in O$ and any $\phi_1,\phi_2\in \R^D$};
            \end{gathered}
        \end{equation}
        \item[$\rm b)$] it holds that
        \begin{equation}
        \begin{gathered}
            \m_x(\kappa \phi)=\kappa\m_x(\phi)\\
            \text{for any $x\in O$, any $\phi \in \R^D$, and any $\kappa\in \R_{\geq 0}$}.
        \end{gathered}
        \end{equation}
        \end{itemize}
        Given a hyperbolic-norm-field $\m$ over $O$, we associate with it the function
    \begin{equation}
        \n\colon O\times \R^D\to \R\colon (x,\phi)\mapsto \n_x(\phi)
    \end{equation}
    given for every $(x,\phi)\in  O\times \R^D$ by
    \begin{equation}
        \n_x(\phi)\coloneqq \max\Big\{-\m_x(\phi),-\m_x(-\phi)\Big\};
    \end{equation}
    the resulting pair $(\m,\n)$ will be called a norm-field-pair over $O$; all the forthcoming terminology introduced for $\m$ will be naturally applied to $(\m,\n)$ as well.

    \begin{rem}
        As follows from the listed conditions in a standard way, any hyperbolic-norm-field is continuous at each point in the base set with respect to the fiber variable, which should be kept in mind everywhere further.
    \end{rem}

    We record the following immediate properties of norm-field-pairs.
     \begin{prop}\label{prop:NFPProp}
      Let $(\m,\n)$ be a norm-field-pair over $O$. Then the following assertions hold:
      \begin{itemize}
          \item[$\rm i)$] given any $x\in O$, the map
          \begin{equation}
              \R^D\to \R\colon \phi\mapsto \n_x(\phi)
          \end{equation}
          is a seminorm on $\R^D$;
           \item[$\rm ii)$] given any $x\in O$ and any $\phi,\phi'\in \R^D$, one has
          \begin{equation}
              \m_x(\phi+\phi')\geq \m_x(\phi)-\n_x(\phi');
          \end{equation}
          \item[$\rm iii)$] given any $x\in O$, one has
          \begin{equation}
              \sup\limits_{\phi\in \B(\zero_D, 1)} \big|\n_x(\phi)\big|= \sup\limits_{\phi\in \B(\zero_D, 1)} \big|\m_x(\phi)\big|.
          \end{equation}
      \end{itemize}
      \begin{proof}
          All of the assertions can be verified through direct computations, so we omit the details.
      \end{proof}
    \end{prop}

Let $\mathfrak{C}$ be a cone-structure over $O$. A hyperbolic-norm-field $\m$ over $O$ will be called adapted to $\mathfrak{C}$ if the following property is satisfied:
\begin{itemize}
      \item[$\rm c)$] it holds that
        \begin{equation}
        \begin{gathered}
            \m_x(\phi)\geq 0\qquad \Leftrightarrow\qquad \phi\in \mathfrak{C}^*_x\\
            \text{for any $x\in O$ and any $\phi\in \R^D$}.
            \end{gathered}
        \end{equation}
        \end{itemize}
        \noindent Here we intentionally associate the term with $\mathfrak{C}$ and not with $\mathfrak{C}^*$, since it is the former that we regard as the primary data.

    \begin{rem}\label{rem:ComPropNF}
       Let us give some comments on what has been considered above. As can be seen from properties $\rm a)$ and $\rm b)$, a hyperbolic-norm-field is nothing but a choice of a hyperbolic-norm, i.e., a superlinear functional, on the cotangent space at every point. The corresponding name is adopted from the work by N. Gigli on so-called hyperbolic Banach spaces (see  \cite[Definition 3.31]{G25}), where a certain hyperbolic counterpart of functional analysis is developed; a caveat worth noting here, rather insignificant though, is that in our definition we require the hyperbolic-norm to be defined on the whole (dual) space, not only, for instance, on a given (dual) cone therein, which moreover forces us to allow this function to take values in the reals, not just in the (extended) nonnegative reals. As should also be noticed, given a hyperbolic-norm on a space, its ``nonnegativity set'' defines a cone there, whence a hyperbolic-norm-field naturally determines a certain cone-structure made of respective pointwise cones. With this taken into account, it should be clear now that property $\rm c)$ just guarantees that the structure thus obtained coincides with the dual cone-structure of a given one. At this stage, it is moreover worth observing that the listed properties are pointwise in nature, i.e., they say nothing about how the emerging pointwise hyperbolic-norms must vary from point to point. Since any cone admits a hyperbolic-norm adapted to it, in the same sense as in property $\rm c)$, which can be easily shown, we deduce that any cone-structure possesses a hyperbolic-norm-field adapted to it. In addition, one more important feature is that all the three mentioned properties are invariant with respect to multiplication by positive real numbers. All this is useful to keep in mind.
    \end{rem}

As noted above, properties $\rm a)$, $\rm b)$, and $\rm c)$ are purely pointwise, so one cannot expect these properties alone to guarantee a sufficiently ``regular'' behavior of the given cone-structure, which, as can be observed from the sequel, is a crucial attribute for the validity of our results. Therefore, below we bring two more properties into play that do this job.

    Let $\mathfrak{C}$ be a cone-structure over $O$. A hyperbolic-norm-field $\m$ over $O$ adapted to $\mathfrak{C}$ will be called tame if the following properties are satisfied:
\begin{itemize}
        \item[$\rm d)$] one has, for any compact set $K\subseteq O$, that
        \begin{equation}
            \sup\limits_{x\in K}\sup\limits_{\phi \in \B(\zero_D,1)}\big|\m_x(\phi)\big|<+\infty;
        \end{equation}
        \item[$\rm e)$] one has, for any compact set $K\subseteq O$ and any $R,\zeta\in \R_{>0}$, that
        \begin{equation}
          \inf\limits_{x\in K\cap \NDP(\mathfrak{C})}\limi\limits_{\substack{x'\to x\\x'\in \NDP(\mathfrak{C})}}\inf\limits_{\substack{\phi\in \R^D\\ |\phi|_{\mathrm{e}}\leq R,\m_{x}(\phi)\geq \zeta}}\frac{\m_{x'}(\phi)}{\m_x(\phi)}>0.
        \end{equation}
        \end{itemize}

        \begin{rem}\label{rem:ComCondAdm}
        Let us give some necessary clarification on the properties above. First, property $\rm d)$ means basically that the corresponding pointwise hyperbolic-norms are locally equi-bounded. In view of \cref{rem:ComPropNF}, it is worth noticing here that, given a hyperbolic-norm-field satisfying properties $\rm a)$, $\rm b)$, and $\rm c)$, it is always possible to renormalize it pointwise so that the new one satisfies already property $\rm d)$ too. Still, the result of this operation may violate property $\rm e)$, which is exactly the property that, under some further reasonable assumptions on a cone-structure, is responsible for the regularity of the structure with respect to the base variable. More precisely, the way one should view the corresponding condition is, loosely speaking, as ``the uniform multiplicative lower semicontinuity'', where the emerging multiplicative lower bound is uniform with respect to both the base variable and the fiber variable; this is instructive to view through \cref{rem:ClCStrUpS}. In practice, this property can be interpreted in the following way: if a covector has a positive hyperbolic norm at a point, then its hyperbolic norm remains positive in some neighborhood of that point (within the nondegeneracy set of a cone-structure), with everything being quantified in a suitable sense. Although complicated, this condition allows us to treat the pointwise-degenerate and pointwise-nondegenerate cases, and even the mixed cases, within a unified framework.
        \end{rem}

    We are ready to give our resulting definition.
\begin{defi}\label{def:AdmCS}
Let $\mathfrak{C}$ be a cone-structure over $O$. The structure $\mathfrak{C}$ will be called admissible if
        \begin{equation}\label{eq:ClND}
            \overline{\NDP}(\mathfrak{C})=\NDP(\mathfrak{C})
        \end{equation}
        and if there exist a tame hyperbolic-norm-field $\m$ over $O$ adapted to $\mathfrak{C}$ and a function $\tau\in \Cont^1(O)$, which will be called a gauge, such that, for any compact set $K\subseteq O$, one has
\begin{equation}\label{eq:UnCaus}
   0< \inf\limits_{x\in K\cap \NDP(\mathfrak{C})} \m_x(\D_x \tau).
\end{equation}
\end{defi}

\begin{rem}
    The role of the mostly technical condition given by \eqref{eq:ClND} lies in excluding some ``pathological'' behavior of a given cone-structure that, as can be quite easily shown, would be inconsistent with our central objective. In turn, the condition given by \eqref{eq:UnCaus} is vital for our exposition, as it guarantees, among other things, the existence of at least one ``strictly causal'' function for a given cone-structure, with its ``causality'' moreover being uniform in a certain sense. Some further motivation behind this can be extracted from \cref{rem:InterSufCondAdm}.
\end{rem}

\begin{rem}
    Let us make the following rather useful observation. As already discussed in \cref{rem:ComPropNF}, properties $\rm a)$, $\rm b)$, $\rm c)$ are pointwise. At the same time, properties $\rm d)$ and $\rm e)$, as well as the conditions given by \eqref{eq:ClND} and \eqref{eq:UnCaus} in the definition above, remain valid when restricting a given cone-structure to smaller open sets. Importantly, all this implies that admissibility is preserved under passing to open subsets of the initial set.
\end{rem}

We record explicitly the following trivial fact.
\begin{prop}\label{prop:DegCStrAdm}
    Let $\mathfrak{C}$ be a pointwise-degenerate cone-structure over $O$. Then the structure $\mathfrak{C}$ is admissible.
    \begin{proof}
        It suffices to choose for a hyperbolic-norm-field the identically zero function and for a gauge any constant function, after which to use the fact that $\DP(\mathfrak{C})=O$.
    \end{proof}
\end{prop}

In the next proposition we fix one rather elementary yet quite convenient general construction for cone-structures, which is instructive to bear in mind as a reference point. In particular, it demonstrates a transparent method of producing admissible cone-structures.
\begin{prop}\label{prop:ProdStrAdmEx}
    Let $O\subseteq \R^D$ be an open set, let $\big(\|\cdot\|_x\big)_{x\in O}$ be a family of norms on $\R^{D-1}$. Then the set
    \begin{equation}
        \mathfrak{C}\coloneqq \Big\{\big(x,(\phi^{\parallel},\phi^{\perp})\big)\in O\times  \R^D\bigm|\phi^{\parallel}\in \R,\phi^{\perp}\in \R^{D-1}, \phi^{\parallel}\geq \|\phi^{\perp}\|_x\Big\}
    \end{equation}
   forms a cone-structure over $O$ that is pointwise-nondegenerate and pointwise-regular. Moreover, if the function
    \begin{equation}
        O\times \R^D\to \R_{\geq 0}\colon \big(x,(\phi^{\parallel},\phi^{\perp})\big)\mapsto \|\phi^{\perp}\|_x
    \end{equation}
    is continuous, then the structure $\mathfrak{C}$ is closed and admissible.
   \begin{proof}
       The first assertion is straightforward, and the closedness of the structure under the additional continuity assumption is also immediate. Its admissibility can then be verified directly by taking the function
       \begin{equation}
           O\times \R^D\to \R\colon \big(x,(\phi^{\parallel},\phi^{\perp})\big)\mapsto \phi^{\parallel}-\|\phi^{\perp}\|^*_x,
       \end{equation}
       where $\|\cdot\|^*_x$ is the dual norm of $\|\cdot\|_x$ for every $x\in O$, as a hyperbolic-norm-field and the function
       \begin{equation}
           O\to \R\colon (x^{\parallel},x^{\perp})\mapsto x^{\parallel}
       \end{equation}
       as a gauge. The proof is therefore complete.
   \end{proof}
\end{prop}

The crucial lemma below provides a rather broad sufficient condition for the admissibility of a cone-structure. Informally speaking, this means that many ``reasonable'' cone-structures are admissible.
\begin{lem}\label{lem:SufCondAdm}
    Let $\mathfrak{C}$ be a closed cone-structure over $O$. Suppose there exists a function $\tau\in \Cont^1(O)$ such that
    \begin{equation}\label{eq:SufCondAdm0}
        \D_x\tau (\xi)>0\qquad \text{for any $x\in O$ and any $\xi\in \big(\mathfrak{C}_x\backslash \{\zero_D\}\big)$}.
    \end{equation}
    Then the structure $\mathfrak{C}$ is admissible.

    \begin{rem}
        Let us note explicitly that the condition in \eqref{eq:SufCondAdm0}, together with the closedness condition, implies that the corresponding cone-structure is also pointwise-regular.
    \end{rem}
\end{lem}
    We proceed with the proof of the lemma.
    \begin{proof}[Proof of \cref{lem:SufCondAdm}]
    We define a function
        \begin{equation}
            \m\colon O\times \R^D\to \R
        \end{equation}
        by stipulating for every $(x,\phi)\in \NDP(\mathfrak{C})\times \R^D$ that
        \begin{equation}\label{eq:SufCondAdm1}
            \m_x(\phi)\coloneqq \inf\limits_{\substack{\xi\in \mathfrak{C}_x\\ |\xi|_{\mathrm{e}}=1}} \frac{\langle \phi,\xi\rangle_{\mathrm{e}}}{\D_x \tau(\xi)}
        \end{equation}
        and for every $(x,\phi)\in \DP(\mathfrak{C})\times \R^D$ that
        \begin{equation}
            \m_x(\phi)=0,
        \end{equation}
        which is clearly well defined. Our corresponding goal is to show that the function $\m$ satisfies all the required properties. Properties $\rm a)$, $\rm b)$, $\rm c)$ follow directly from the definition above. In turn, property $\rm d)$ can be easily deduced by noticing that
        \begin{equation}
            \inf\limits_{x\in K\cap \NDP(\mathfrak{C})}\inf\limits_{\substack{\xi\in \mathfrak{C}_x\\ |\xi|_{\mathrm{e}}=1}}\D_x\tau(\xi)>0
        \end{equation}
        for any compact set $K\subseteq O$, which, in turn, easily follows from the condition in \eqref{eq:SufCondAdm0} and the closedness of $\mathfrak{C}$. So, we need now to check property $\rm e)$.

       We make the following intermediate claim: given $x\in \NDP(\mathfrak{C})$ and $\phi\in \R^D$, together with a sequence $(x_n)_{n\in \Nat}\subseteq \NDP(\mathfrak{C})$ converging to $x$ and a sequence $(\phi_n)_{n\in \Nat}\subseteq \R^D$ converging to $\phi$, it holds that
       \begin{equation}\label{eq:SufCondAdm2}
           \m_x(\phi)\leq\limi\limits_{n\to +\infty}\m_{x_n}(\phi_n).
       \end{equation}
       Indeed, fixing such pieces of data, since the infimum in \eqref{eq:SufCondAdm1} is clearly attained, for each $n\in \Nat$, we can find $\xi_n\in \mathfrak{C}_{x_n}$ with $|\xi_n|_{\mathrm{e}}=1$ such that
       \begin{equation}\label{eq:SufCondAdm3}
           \m_{x_n}(\phi_n)=\frac{\langle \phi_n,\xi_n\rangle_{\mathrm{e}}}{\D_{x_n} \tau(\xi_n)}.
       \end{equation}
       Passing to a subsequence, not relabeled, we can assume that the sequence $(\xi_n)_{n\in \Nat}$ converges to some $\xi\in \R^D$ with $|\xi|_{\mathrm{e}}=1$, as well as that the lower limit in \eqref{eq:SufCondAdm2} is realized. Since the structure $\mathfrak{C}$ is closed, we deduce also that $\xi\in \mathfrak{C}_x$. This immediately implies that
       \begin{equation}
           \m_x(\phi)\leq \frac{\langle \phi,\xi\rangle_{\mathrm{e}}}{\D_{x} \tau(\xi)},
       \end{equation}
       while the right-hand side here is equal to
       \begin{equation}
           \lim\limits_{n\to +\infty} \frac{\langle \phi_n,\xi_n\rangle_{\mathrm{e}}}{\D_{x_n} \tau(\xi_n)},
       \end{equation}
       which, combined with \eqref{eq:SufCondAdm3}, gives the desired inequality.

To verify property $\rm e)$, we fix a compact set $K\subseteq O$ and $R,\zeta\in \R_{>0}$. Pick $x\in K\cap \NDP(\mathfrak{C})$, after which pick a sequence $(x_n)_{n\in \Nat}\subseteq \NDP(\mathfrak{C})$ converging to $x$ and a sequence $(\phi_n)_{n\in \Nat}\subseteq \R^D$ with $|\phi_n|_{\mathrm{e}}\leq R$ and $\m_x(\phi_n)\geq \zeta$. Without loss of generality we may assume that the sequence $(\phi_n)_{n\in \Nat}$ converges to some $\phi\in \R^D$ with $|\phi|_{\mathrm{e}}\leq R$. Since the function $\m_x$ is continuous, we have that $\m_x(\phi)\geq \zeta$ and that
\begin{equation}
    \m_x(\phi)=\lim\limits_{n\to +\infty}\m_x(\phi_n).
\end{equation}
       Combining this with \eqref{eq:SufCondAdm2}, we clearly get that
       \begin{equation}
           \limi\limits_{n\to +\infty} \frac{\m_{x_n}(\phi_n)}{\m_x(\phi_n)}\geq 1.
       \end{equation}
       Altogether, this indeed leads to the desired estimate.

       The fact that the set $\NDP(\mathfrak{C})$ is closed in $O$ is stated in \cref{prop:ClNDPClCStr}. In turn, for the role of a gauge in \cref{def:AdmCS}, we just take $\tau$, which can be checked to fit directly via the definition of $\m$.

       The proof is complete.
    \end{proof}

\begin{rem}\label{rem:InterSufCondAdm}
Let us give some comments on the sufficient condition for the admissibility provided by the statement above. First, functions satisfying the lemma premise are usually, especially in Lorentzian geometry, called temporal, at least for geometrically more restrictive cone-structures, and play an important role in the corresponding field. This having been said, we get a rather explicit conclusion in \cref{lem:SufCondAdm}: a closed cone-structure that possesses a temporal function is admissible. This circumstance demonstrates the generality of the introduced notion. On top of that, the presented sufficient condition turns out to be almost a complete characterization of the admissibility. More precisely, one can show, with a bit of work, that a cone-structure is admissible if and only if the cone-structure made of the closures of respective pointwise cones satisfies the hypothesis in the previous lemma. We, however, leave the remaining details to the interested reader.
\end{rem}

As the conclusion to the section, let us explicitly describe how Minkowski spaces embed into the presented setting. Let $d\in \Nat$. We consider the set
\begin{equation}
    \R^{d+1}\times \Big\{(\phi^{\parallel},\phi^{\perp})\in\R^{d+1}\bigm| \phi^{\parallel}\in \R, \phi^{\perp}\in \R^d, \phi^{\parallel}\geq |\phi^{\perp}|_{\mathrm{e}}\Big\},
\end{equation}
which can be seen to fall within the scope of \cref{prop:ProdStrAdmEx} and hence is a cone-structure over $\R^{d+1}$ that is moreover pointwise-nondegenerate, pointwise-regular, closed, and admissible. In accordance with this, the space $\R^{d+1}$ endowed with the structure above will be denoted by $\R^{1,d}$ and will be referred to as the Minkowski space of the signature $(1,d)$.

\section{Main part}\label{ss:MP}
In this section, we provide the full proof of our structural theorem in its general form.

We start with the following elementary statement that will be useful in the sequel.
\begin{prop}\label{prop:FuncProp}
    Let $h\colon \R\to \R$ be a continuous $1$-periodic function, let $D\in \Nat$, let $K\subseteq \R^D$ be a compact set, let $\nu\colon \R^D\to \R$ be a continuous function. Then it holds, for some $s\in [0,1)$, that
    \begin{equation}\label{eq:FuncProp0}
        \mathcal{L}^D\bigg(\Big\{x\in K\mid h\big(\nu(x)+s\big)=1\Big\}\bigg)\geq \mathcal{L}^D(K)\mathcal{L}^1\Big(\big\{t\in [0,1)\mid h(t)=1\big\}\Big) .
    \end{equation}
    \begin{proof}
       Let us put
        \begin{equation}
            T\coloneqq \big\{t\in \R\mid h(t)=1\big\}.
        \end{equation}
        Since the function $h$ is $1$-periodic, the function $\1_T$ is also $1$-periodic. Then, as the set $T$ is closed, we easily deduce that the function
        \begin{equation}
            K\times \R\to \R_{\geq 0}\colon (x,s)\mapsto \1_T\big(\nu(x)+s\big)
        \end{equation}
        is Borel. This, with the help of the Tonelli theorem, allows us to write the following chain:
        \begin{equation}
        \begin{gathered}
            \int\limits_{[0,1)}\mathcal{L}^D\bigg(\Big\{x\in K\bigm| h\big(\nu(x)+s\big)=1\Big\}\bigg)\D\mathcal{L}^1(s)=\int\limits_{[0,1)}\int\limits_{K} \1_T\big(\nu(x)+s\big)\D\mathcal{L}^D(x) \D \mathcal{L}^1(s)=\\
            =\int\limits_K \int\limits_{[0,1)}\1_T\big(\nu(x)+s\big)\D \mathcal{L}^1(s)\D \mathcal{L}^D(x)=\\
            =\int\limits_K \int\limits_{[0,1)}\1_T(s)\D \mathcal{L}^1(s)\D \mathcal{L}^D(x)= \mathcal{L}^D(K)\mathcal{L}^1\big(T\cap [0,1)\big).
            \end{gathered}
        \end{equation}
        This immediately implies the existence of $s\in [0,1)$ for which the inequality in \eqref{eq:FuncProp0} holds, which allows us to conclude the proof.
    \end{proof}
\end{prop}

Below we build our key technical tool for the subsequent approximation argument, namely periodic functions with certain suitable properties.
\begin{prop}\label{prop:FuncExist}
    Let $\varepsilon\in (0,1)$. Then there exist $\Cont^{\infty}$-smooth $1$-periodic functions $h,H\colon \R\to \R$ such that the following properties hold:
    \begin{gather}
        \text{the function $h$ is the derivative of $H$};\label{eq:FuncExist01}\\
        -\frac{2}{\varepsilon}\leq h(t)\leq 1\qquad \text{for any $t\in \R$};\label{eq:FuncExist02}\\
        \big|H(t)\big|\leq 1\qquad \text{for any $t\in \R$};\label{eq:FuncExist03}\\
        \mathcal{L}^1\Big(\big\{t\in [0,1)\mid h(t)=1\big\}\Big)\geq 1-\varepsilon\label{eq:FuncExist04}.
    \end{gather}
    \begin{proof}
        We find first a $\Cont^{\infty}$-smooth $1$-periodic function $\varrho\colon \R\to \R_{\geq 0}$ such that
        \begin{equation}
           \varrho^{-1}(\R_{>0})\cap  \big[-\tfrac{1}{2},\tfrac{1}{2}\big]\subseteq \big(-\tfrac{\varepsilon}{4},\tfrac{\varepsilon}{4}\big)
        \end{equation}
        and
        \begin{equation}\label{eq:FuncExist1}
            \int\limits_{\big[-\frac{1}{2},\frac{1}{2}\big]} \varrho(t)\D \mathcal{L}^1(t)=1.
        \end{equation}
        We then put
        \begin{equation}
            T\coloneqq \mathbb{Z}+\big[-\tfrac{\varepsilon}{4},\tfrac{\varepsilon}{4}\big]
        \end{equation}
        and define a $\Cont^{\infty}$-smooth $1$-periodic function $\rho\colon \R\to \R_{\geq 0}$ by stipulating for every $t\in \R$ that
        \begin{equation}\label{eq:FuncExist2}
            \rho(t)\coloneqq \frac{2}{\varepsilon}\int\limits_{\big(-\frac{1}{2},\frac{1}{2}\big)} \varrho(t')\1_T(t-t')\D \mathcal{L}^1(t').
        \end{equation}
        In other words, the function $\rho$ is nothing but the convolution on the set $[0,1)$ viewed as a circle of the $1$-periodic functions $\varrho$ and $\frac{2}{\varepsilon}\1_T$. This perspective allows us to derive for $\rho$, from all the above facts, the following properties:
        \begin{gather}
\int\limits_{[0,1)}\rho(t)\D\mathcal{L}^1(t)=1;\label{eq:prop:FuncExist3}\\
            \mathcal{L}^1\Big(\big\{t\in [0,1)\mid \rho(t)\neq 0\big\}\Big)\leq \varepsilon.\label{eq:FuncExist4}
        \end{gather}
        Also, from \eqref{eq:FuncExist1} and \eqref{eq:FuncExist2} it easily follows that
        \begin{equation}\label{eq:FuncExist5}
            \big|\rho(t)\big|\leq \frac{2}{\varepsilon} \qquad \text{for any $t\in \R$}.
        \end{equation}

        We now let the function $h$ be given by
        \begin{equation}
            h\coloneqq \1_{\R} -\rho,
        \end{equation}
        which can be seen to be $\Cont^{\infty}$-smooth and $1$-periodic, as well as to satisfy the properties given in \eqref{eq:FuncExist02} and \eqref{eq:FuncExist04}, as follows from \eqref{eq:FuncExist4} and \eqref{eq:FuncExist5}. Moreover, we also observe, with the help of \eqref{eq:prop:FuncExist3}, that
        \begin{equation}\label{eq:FuncExist6}
            \int\limits_{[0,1)}h(t)\D \mathcal{L}^1(t)=0.
        \end{equation}
        In turn, we let the function $H$ be given for every $t\in \R$ by
        \begin{equation}
            H(t)\coloneqq \int\limits_0^t h(t')\D\mathcal{L}^1(t'),
 \end{equation}
 understood in the oriented sense, which immediately implies that the function $H$ is $\Cont^{\infty}$-smooth as well. From \eqref{eq:FuncExist6} we also deduce that the function $H$ is $1$-periodic. This, in combination with \eqref{eq:prop:FuncExist3}, allows us to write for any $t\in \R$ that
 \begin{equation}
     \big|H(t)\big|=\Bigg|t-\int\limits_0^t \rho(t')\D \mathcal{L}^1(t')\Bigg|\leq 1,
 \end{equation}
 which is exactly the property given in \eqref{eq:FuncExist03}.

 The proof is thus complete.
    \end{proof}
\end{prop}

We are in a position to establish the cornerstone lemma containing the approximation procedure announced in \cref{ss:Intr}.
\begin{lem}\label{lem:ApproxStep}
    Let $D\in \Nat$, let $O\subseteq \R^D$ be a nonempty open set, let $\mathfrak{C}$ be a cone-structure over $O$ with
    \begin{equation}\label{eq:ApproxStep01}
        \overline{\NDP}(\mathfrak{C})=\NDP(\mathfrak{C}),
    \end{equation}
    let $(\m,\n)$ be a tame norm-field-pair adapted to $\mathfrak{C}$. Let $\tau\in \Cont^1(O)$ be a $\mathfrak{C}$-causal function. Let $E\subseteq O$ be an $\mathcal{L}^D$-measurable set with $\mathcal{L}^D(E)>0$, let $\omega\colon E\to \R^D$ be an $\mathcal{L}^D$-measurable $\mathfrak{C}$-causal field. Let $K\subseteq E$ be a compact set with $\mathcal{L}^D(K)>0$ such that the field $\omega$ is continuous on $K$. Suppose it holds, for some $\upsilon\in \R_{>0}$, that
    \begin{equation}\label{eq:ApproxStep02}
      \upsilon\leq \inf\limits_{x\in K\cap \NDP(\mathfrak{C})} \m_x(\D_x \tau).
    \end{equation}
    Let $u\in \Cont^1(O)$ be a $\mathfrak{C}$-causal function, let $\alpha\in \R_{>0}$ be such that
    \begin{equation}\label{eq:ApproxStep03}
       \mathsf{n}_x\Big(\D_x u-\omega_x-\alpha\D_x \tau\Big)\leq \frac{\alpha}{8} \upsilon\qquad \text{for any $x\in K$}
    \end{equation}
    and
    \begin{equation}\label{eq:ApproxStep04}
       \Big|\D_x u-\omega_x-\alpha\D_x \tau\Big|_{\mathrm{e}}\leq \frac{\alpha}{8}\qquad \text{for any $x\in K$},
    \end{equation}
    let $\varepsilon\in (0,1)$ and $\eta\in \R_{>0}$. Then there exist a compact set $K'\subseteq K$ and a function $w\in \Cont^{\infty}_{\mathrm{c}}(O)$ such that the following properties hold:
    \begin{gather}
        \mathcal{L}^D(K')\geq (1-\varepsilon)^2\mathcal{L}^D(K);\label{eq:ApproxStep05}\\
        \D_x(u+w)\in \mathfrak{C}^*_x\qquad \text{for any $x\in O$};\label{eq:ApproxStep06}\\
        \mathsf{n}_x\Big(\D_x (u+w)-\omega_x-\frac{\alpha}{4}\D_x \tau\Big)\leq \frac{\alpha}{32}\upsilon\qquad \text{for any $x\in K'$};\label{eq:ApproxStep07}\\
        \Big|\D_x (u+w)-\omega_x-\frac{\alpha}{4}\D_x \tau\Big|_{\mathrm{e}}\leq \frac{\alpha}{32}\qquad \text{for any $x\in K'$};\label{eq:ApproxStep08}\\
        \big|w(x)\big|\leq \eta\qquad \text{for any $x\in \R^D$};\label{eq:ApproxStep09}\\
        \big|\D_x w\big|_{\mathrm{e}}\leq \frac{3\alpha}{2\varepsilon}\Big(1+\sup\limits_{x'\in K} \big|\D_{x'} \tau\big|_{\mathrm{e}}\Big)\qquad \text{for any $x\in \R^D$}\label{eq:ApproxStep010}.
    \end{gather}
\end{lem}
\begin{rem}
    Before proceeding with the proof of the statement above, let us give some clarifying comments on its content. The essence of the lemma can be summarized as follows: given a causal $\Cont^1$-smooth function whose differential approximates a given causal field (shifted by a small ``strictly causal'' term) on a given compactum, we can find another such function whose differential approximates the field (shifted by a smaller ``strictly causal'' term) even better on a slightly smaller compactum, all of this in a controlled way. This passage can be extracted from the listed formulas. Also, let us clarify that the presence of two analogous types of inequalities, namely in \eqref{eq:ApproxStep03}, \eqref{eq:ApproxStep04} and \eqref{eq:ApproxStep07}, \eqref{eq:ApproxStep08}, is due to the fact that the ones involving $\n$ are more convenient for the causality estimates, while the ones involving $|\cdot|_{\mathrm{e}}$ are better suited for the convergence estimates.
\end{rem}
 We return to proving the stated lemma.
    \begin{proof}[Proof of \cref{lem:ApproxStep}]
        Let $\widetilde{O}\subseteq O$ be a bounded open set with $K\subseteq \widetilde{O}$ and $\Cl(\widetilde{O})\subseteq O$. Put then
        \begin{equation}\label{eq:ApproxStep1}
            B\coloneqq 1+\frac{4}{\varepsilon} \sup\limits_{x\in K} \Big(\big|\D_x u\big|_{\mathrm{e}}+|\omega_x|_{\mathrm{e}}+\alpha\big|\D_x \tau\big|_{\mathrm{e}}\Big)<+\infty.
        \end{equation}
        In turn, by property $\rm e)$ of $\m$, we can also find $A\in (0,1)$ such that
        \begin{equation}
            \inf\limits_{x\in K\cap \NDP(\mathfrak{C})}\limi\limits_{\substack{x'\to x\\x'\in \NDP(\mathfrak{C})}} \inf\limits_{\substack{\phi\in \R^D\\ |\phi|_{\mathrm{e}}\leq B, \m_x(\phi)\geq \frac{\alpha}{4}\upsilon}} \frac{\m_{x'}(\phi)}{\m_x(\phi)} >A.
        \end{equation}
        In addition, let $h,H$ be the functions as in \cref{prop:FuncExist} built with respect to $\varepsilon$.

        Since the fields $\D\tau$ and $\D u$ are continuous on $O$ and the field $\omega$ is continuous on $K$, by property $\rm d)$ of $\m$ and assertion $\rm iii)$ in \cref{prop:NFPProp}, with the help of the Cantor theorem, we can find $\delta_0\in \R_{>0}$ such that
        \begin{gather}
            \sup\limits_{\substack{x,x'\in \widetilde{O}\\ |x'-x|_{\mathrm{e}}\leq\delta_0}} \mathsf{n}_x\big(\D_{x'} u-\D_x u\big)\leq \frac{\alpha}{64}A \upsilon,\label{eq:ApproxStep2}\\
            \sup\limits_{\substack{x,x'\in \widetilde{O}\\ |x'-x|_{\mathrm{e}}\leq \delta_0}} \big|\D_{x'} u-\D_x u\big|_{\mathrm{e}}\leq \frac{\alpha}{64},\label{eq:ApproxStep3}\\
            \sup\limits_{\substack{x,x'\in \widetilde{O}\\ |x'-x|_{\mathrm{e}}\leq \delta_0}} \mathsf{n}_x\big(\D_{x'} \tau-\D_x \tau\big)\leq \frac{1}{32}\upsilon,\label{eq:ApproxStep4}\\
            \sup\limits_{\substack{x,x'\in \widetilde{O}\\ |x'-x|_{\mathrm{e}}\leq \delta_0}} \big|\D_{x'} \tau-\D_x \tau\big|_{\mathrm{e}}\leq \frac{1}{32},\label{eq:ApproxStep5}\\
            \sup\limits_{\substack{x,x'\in K\\ |x'-x|_{\mathrm{e}}\leq \delta_0}} \mathsf{n}_x(\omega_{x'}-\omega_x)\leq \frac{\alpha}{128}\upsilon,\label{eq:ApproxStep6}\\
            \sup\limits_{\substack{x,x'\in K\\ |x'-x|_{\mathrm{e}}\leq \delta_0}} |\omega_{x'}-\omega_x|_{\mathrm{e}}\leq \frac{\alpha}{128}\label{eq:ApproxStep7}
 \end{gather}
 and such that the $\delta_0$-neighborhood of $K$ still lies in $\widetilde{O}$. After that, applying property $\rm e)$ of $\m$ in combination with the condition in \eqref{eq:ApproxStep01} and the Vitali covering theorem (in the form given, for instance, in \cite[Theorem 2.2]{M99}), we can find, for a finite index set $\mathcal{J}\subseteq \Nat$, points $x_j\in K$, $j\in \mathcal{J}$, and radii $\delta_j\in (0,\delta_0)$, $j\in \mathcal{J}$, with the following properties:
        \begin{gather}
        \text{the family $\big(\B(x_j,\delta_j)\big)_{j\in \mathcal{J}}$ is disjoint};\label{eq:ApproxStep8}\\
        \B(x_j,\delta_j) \subseteq \widetilde{O}\qquad \text{for each $j\in \mathcal{J}$};\label{eq:ApproxStep9}\\
            \B(x_j,\delta_j) \subseteq \DP(\mathfrak{C})\qquad \text{for each $j\in \mathcal{J}$ with $x_j\in \DP(\mathfrak{C})$};\label{eq:ApproxStep10}\\
                     \inf\limits_{x\in \B(x_j,\delta_j)\cap \NDP(\mathfrak{C})}\inf\limits_{\substack{\phi\in \R^D\\ |\phi|_{\mathrm{e}}\leq B,\m_{x_j}(\phi)\geq \frac{\alpha}{4}\upsilon}} \frac{\m_{x}(\phi)}{\m_{x_j}(\phi)}\geq A \qquad \text{for each $j\in \mathcal{J}$}\label{eq:ApproxStep11};\\
            \mathcal{L}^D\bigg(K\Big\backslash \bigcup\limits_{j\in \mathcal{J}}\B(x_j,\delta_j)\bigg)\leq \tfrac{\varepsilon}{2}\mathcal{L}^D(K).\label{eq:ApproxStep12}
        \end{gather}
        For brevity, for each $j\in \mathcal{J}$, let $Q_j$ denote the interior of $\B(x_j,\delta_j)$, with which it also holds that $\mathcal{L}^D(Q_j)=\mathcal{L}^D\big(\B(x_j,\delta_j)\big)$, which will be tacitly used in what follows.

        We fix $j\in \mathcal{J}$.
       
       Find a compact set $K_j\subseteq K\cap Q_j$ such that
        \begin{equation}\label{eq:ApproxStep13}
            \mathcal{L}^D(K_j)\geq  \big(1-\tfrac{\varepsilon}{2}\big)\mathcal{L}^D(K\cap Q_j).
        \end{equation}
        Also, find a function $r_j\in \Cont^{\infty}_{\mathrm{c}}(Q_j)$ and an open set $O_j\subseteq Q_j$ with $K_j\subseteq O_j$ such that 
        \begin{equation}\label{eq:ApproxStep14}
            0\leq r_j(x)\leq 1\qquad \text{for any $x\in Q_j$}
        \end{equation}
        and
        \begin{equation}\label{eq:ApproxStep15}
            r_j(x)=1\qquad \text{for any $x\in O_j$},
        \end{equation}
which is well known to be possible.

        Now let us put $\omega_j\coloneqq \omega_{x_j}$, $\omega_j'\coloneqq \omega_j+\frac{\alpha}{4}\D_{x_j}\tau$, $\lambda_j\coloneqq \D_{x_j} u$, $\lambda_j'\coloneqq \lambda_j-\omega'_j$. First, from \eqref{eq:ApproxStep02} and from properties $\rm a)$, $\rm b)$, $\rm c)$ of $\m$ it follows that
        \begin{equation}\label{eq:ApproxStep16}
            \m_{x_j}(\omega_j')\geq \frac{\alpha}{4}\m_{x_j}\big(\D_{x_j}\tau\big)\geq \frac{\alpha}{4}\upsilon\geq 0\qquad \text{if $x_j\in \NDP(\mathfrak{C})$}.
        \end{equation}
        Then, since
        \begin{equation}
            \lambda_j'=\D_{x_j} u-\omega_j-\frac{\alpha}{4}\D_{x_j} \tau=\frac{3\alpha}{4}\D_{x_j} \tau+\big(\D_{x_j} u-\omega_j-\alpha \D_{x_j}\tau\big),
        \end{equation}
        we can write, via \eqref{eq:ApproxStep02} and \eqref{eq:ApproxStep03}, assertion $\rm ii)$ in \cref{prop:NFPProp}, and property $\rm b)$ of $\m$, that
        \begin{equation}\label{eq:ApproxStep17}
            \m_{x_j}(\lambda_j')\geq \frac{3\alpha}{4}\upsilon -\frac{\alpha}{8}\upsilon=\frac{5\alpha}{8}\upsilon\geq 0\qquad \text{if $x_j\in \NDP(\mathfrak{C})$}
        \end{equation}
        and, via the condition given in \eqref{eq:ApproxStep04}, that
        \begin{equation}\label{eq:ApproxStep18}
            |\lambda'_j|_{\mathrm{e}}\leq \frac{3\alpha}{4}\big|\D_{x_j} \tau\big|_{\mathrm{e}}+\frac{\alpha}{8}.
        \end{equation}
In addition, via property $\rm d)$ of $\m$ and assertion $\rm iii)$ in \cref{prop:NFPProp}, we find $a_j\in \R_{>0}$ such that the following properties hold:
        \begin{gather}
            1\leq a_j\eta;\label{eq:ApproxStep19}\\
            \mathsf{n}_x\big(\D_x r_j\big)\leq \frac{\alpha a_j}{8} A\upsilon\qquad \text{for any $x\in O$}\label{eq:ApproxStep20};\\
            \big|\D_x r_j\big|_{\mathrm{e}}\leq \alpha a_j\qquad \text{for any $x\in O$}\label{eq:ApproxStep21}.
        \end{gather}

        We now fix an arbitrary ``phase'' $s_j\in \R$, which is to be determined shortly.

       Define a function $\nu_j\in \Cont^{\infty}(\R^D)$, which is in fact affine, by stipulating for every $x\in \R^D$ that
        \begin{equation}\label{eq:ApproxStep22}
            \nu_j(x)\coloneqq a_j\langle \lambda_j', x\rangle_{\mathrm{e}}+s_j
        \end{equation}
        and then define a function $w_j\in \Cont^{\infty}_{\mathrm{c}}(Q_j)$ by stipulating for every $x\in \R^D$ that
        \begin{equation}\label{eq:ApproxStep23}
            w_j(x)\coloneqq -\frac{H\big(\nu_j(x)\big)}{a_j}r_j(x).
        \end{equation}
        This, in view of \eqref{eq:FuncExist03}, \eqref{eq:ApproxStep14}, and \eqref{eq:ApproxStep19}, clearly implies that
        \begin{equation}\label{eq:ApproxStep24}
            \big|w_j(x)\big|\leq \eta\qquad \text{for any $x\in \R^D$}.
        \end{equation}
        In turn, differentiating the formula in \eqref{eq:ApproxStep23}, we get, taking also \eqref{eq:FuncExist01} and \eqref{eq:ApproxStep22} into account, that
        \begin{equation}\label{eq:ApproxStep25}
            \D_x w_j=-r_j(x)h\big(\nu_j(x)\big)\lambda'_j-\frac{H\big(\nu_j(x)\big)}{a_j}\D_x r_j\qquad \text{for any $x\in \R^D$},
        \end{equation}
        whence we can write that
        \begin{equation}
        \begin{gathered}\label{eq:ApproxStep26}
            \big|\D_x w_j\big|_{\mathrm{e}}\leq \Big|r_j(x)h\big(\nu_j(x)\big)\Big||\lambda_j'|_{\mathrm{e}}+\frac{\Big|H\big(\nu_j(x)\big)\Big|}{a_j} \big|\D_x r_j\big|_{\mathrm{e}}\qquad \text{for any $x\in \R^D$},
            \end{gathered}
        \end{equation}
        which, together with \eqref{eq:FuncExist02}, \eqref{eq:FuncExist03}, \eqref{eq:ApproxStep14}, \eqref{eq:ApproxStep18}, and \eqref{eq:ApproxStep21}, implies that
         \begin{equation}\label{eq:ApproxStep27}
            |\D_x w_j|_{\mathrm{e}}\leq \frac{3\alpha}{2\varepsilon}\big|\D_{x_j} \tau\big|_{\mathrm{e}}+\frac{\alpha}{4\varepsilon}+\alpha\leq \frac{3\alpha}{2\varepsilon}\Big(1+\big|\D_{x_j} \tau\big|_{\mathrm{e}}\Big)\qquad \text{for any $x\in \R^D$}.
        \end{equation}

We now make the following claim:
\begin{equation}\label{eq:ApproxStep28}
    \D_x(u+w_j)\in \mathfrak{C}^*_x\qquad \text{for any $x\in O$}.
\end{equation}
In the case $x\in \DP(\mathfrak{C})$, the inclusion above is straightforward due to \cref{rem:ClCausAlbTh}, so further it suffices to deal with the case $x\in \NDP(\mathfrak{C})$. On the other hand, since the support of $w_j$ lies in $Q_j$ and since the function $u$ is $\mathfrak{C}$-causal, we can clearly assume that $x\in Q_j$. So, we pick $x\in Q_j\cap \NDP(\mathfrak{C})$, which, by \eqref{eq:ApproxStep10}, implies also that $x_j\in \NDP(\mathfrak{C})$. Notice, by \eqref{eq:FuncExist02} and \eqref{eq:ApproxStep14}, that
        \begin{equation}
            r_j(x)h\big(\nu_j(x)\big)\leq 1,
        \end{equation}
        so, as we clearly have that
        \begin{equation}
            \lambda_j-r_j(x)h\big(\nu_j(x)\big)\lambda'_j=\omega_j'+\Big(1-r_j(x)h\big(\nu_j(x)\big)\Big)\lambda'_j,
        \end{equation}
        we can write, via the inequalities in \eqref{eq:ApproxStep16} and \eqref{eq:ApproxStep17} and properties $\rm a)$ and $\rm b)$ of $\m$, that
        \begin{equation}\label{eq:ApproxStep29}
            \m_{x_j}\Big(\lambda_j-r_j(x)h\big(\nu_j(x)\big)\lambda'_j\Big)\geq \m_{x_j}(\omega_j')+\Big(1-r_j(x)h\big(\nu_j(x)\big)\Big)\m_{x_j}(\lambda'_j)\geq \frac{\alpha}{4}\upsilon.
        \end{equation}
      Additionally, we can write, via \eqref{eq:ApproxStep25} and assertions $\rm i)$ and $\rm ii)$ in \cref{prop:NFPProp}, the following chain:
        \begin{equation}\label{eq:ApproxStep30}
        \begin{gathered}
            \m_x\big(\D_x (u+w_j)\big)\geq \m_x\Big(\lambda_j-r_j(x)h\big(\nu_j(x)\big)\lambda'_j\Big)-\\
            -\n_x\Big(\D_x (u+w_j)-\lambda_j+r_j(x)h\big(\nu_j(x)\big)\lambda'_j\Big)\geq \\
            \geq\m_x\Big(\lambda_j-r_j(x)h\big(\nu_j(x)\big)\lambda'_j\Big)-\\
            - \n_x\big(\D_x u-\D_{x_j} u\big)-\frac{\Big|H\big(\nu_j(x)\big)\Big|}{a_j} \n_x\big(\D_x r_j\big).
            \end{gathered}
        \end{equation}
        Observe also, by \eqref{eq:FuncExist02}, \eqref{eq:ApproxStep1}, and \eqref{eq:ApproxStep14}, that
        \begin{equation}
            \Big|\lambda_j-r_j(x)h\big(\nu_j(x)\big)\lambda'_j\Big|_{\mathrm{e}}\leq B.
        \end{equation}
        This, combined with \eqref{eq:ApproxStep29} and \eqref{eq:ApproxStep30}, implies, due to \eqref{eq:FuncExist03}, \eqref{eq:ApproxStep2}, \eqref{eq:ApproxStep11}, \eqref{eq:ApproxStep20} and the arbitrariness of $x$, that
        \begin{equation}\label{eq:ApproxStep31}
            \m_x\big(\D_x(u+w_j)\big)\geq \frac{\alpha}{4}A\upsilon-\frac{\alpha}{64}A\upsilon-\frac{\alpha}{8}A\upsilon=\frac{7\alpha}{64}A\upsilon>0.
        \end{equation}
        In view of property $\rm c)$ of $\m$, the claim is therefore indeed verified.

       The next step is to describe the choice of the phase $s_j$. Apply \cref{prop:FuncProp} to the compact set $K_j$ and the continuous function
       \begin{equation}
           \R^D\to \R\colon x\mapsto a_j\langle \lambda_j',x\rangle_{\mathrm{e}},
       \end{equation}
       which gives us the existence of $s_j\in \R$ such that for the set
       \begin{equation}\label{eq:ApproxStep32}
           K_j'\coloneqq \Big\{x\in K_j\bigm| h\big(a_j\langle \lambda_j',x\rangle_{\mathrm{e}}+s_j\big)=1\Big\},
       \end{equation}
       which can be easily seen to be compact, we have that
       \begin{equation}
           \mathcal{L}^D(K_j')\geq \mathcal{L}^D(K_j)\mathcal{L}^1\Big(\big\{t\in [0,1)\mid h(t)=1\big\}\Big)
       \end{equation}
       and hence, in light of \eqref{eq:FuncExist04}, that
       \begin{equation}\label{eq:ApproxStep33}
           \mathcal{L}^D(K_j')\geq (1-\varepsilon)\mathcal{L}^D(K_j).
       \end{equation}
       Pick $x\in K_j'$. From \eqref{eq:ApproxStep15} it follows that $r_j(x)=1$ and $\D_x r_j=\zero_D$, while from \eqref{eq:ApproxStep22} and \eqref{eq:ApproxStep32} it follows that $h\big(\nu_j(x)\big)=1$, whence, by \eqref{eq:ApproxStep25}, we get that
        \begin{equation}
            \D_x w_j=-\lambda_j'.
        \end{equation}
       This, in turn, implies that
        \begin{equation}
            \D_x(u+w_j)-\omega_x-\tfrac{\alpha}{4}\D_x \tau=(\D_x u-\lambda_j)+(\omega_j-\omega_x)+\tfrac{\alpha}{4}\big(\D_{x_j}\tau -\D_x \tau\big),
        \end{equation}
        and hence, due to the arbitrariness of $x$, we can write, using assertion $\rm i)$ in \cref{prop:NFPProp} in combination with \eqref{eq:ApproxStep2}, \eqref{eq:ApproxStep4}, and \eqref{eq:ApproxStep6}, that
        \begin{equation}\label{eq:ApproxStep34}
            \n_x\Big(\D_x(u+w_j)-\omega_x-\tfrac{\alpha}{4}\D_x \tau\Big)\leq \frac{\alpha}{64}\upsilon+\frac{\alpha}{128}\upsilon+\frac{\alpha}{128}\upsilon=\frac{\alpha}{32}\upsilon\qquad \text{for any $x\in K_j'$}
        \end{equation}
        and, exploiting \eqref{eq:ApproxStep3}, \eqref{eq:ApproxStep5}, and \eqref{eq:ApproxStep7}, that
        \begin{equation}\label{eq:ApproxStep35}
            \Big|\D_x(u+w_j)-\omega_x-\tfrac{\alpha}{4}\D_x \tau\Big|_{\mathrm{e}}\leq \frac{\alpha}{64}+\frac{\alpha}{128}+\frac{\alpha}{128}=\frac{\alpha}{32}\qquad \text{for any $x\in K_j'$}.
        \end{equation}

        It remains to combine everything we have. First we let the compact set $K'$ be given by
        \begin{equation}
            K'\coloneqq \bigcup\limits_{j\in \mathcal{J}} K'_j,
        \end{equation}
        which indeed lies in $K$. And then we let the function $w$ be given by
        \begin{equation}
            w\coloneqq \sum\limits_{j\in \mathcal{J}} w_j,
        \end{equation}
        which indeed lies in $\Cont^{\infty}_{\mathrm{c}}(O)$. With this, keeping also in mind the facts that the supports of $w_j$, $j\in \mathcal{J}$, are disjoint and that the support of $w$ is contained in the union of $Q_j$, $j\in \mathcal{J}$, we now observe the following: the validity of \eqref{eq:ApproxStep05} follows from \eqref{eq:ApproxStep12}, \eqref{eq:ApproxStep13}, \eqref{eq:ApproxStep33}; the validity of \eqref{eq:ApproxStep06} follows from \eqref{eq:ApproxStep28}; the validity of \eqref{eq:ApproxStep07} follows from \eqref{eq:ApproxStep34}; the validity of \eqref{eq:ApproxStep08} follows from \eqref{eq:ApproxStep35}; the validity of \eqref{eq:ApproxStep09} follows from \eqref{eq:ApproxStep24}; the validity of \eqref{eq:ApproxStep010} follows from \eqref{eq:ApproxStep27}.

        The proof is thus complete.
    \end{proof}

It remains only to turn the lemma above into a suitable iteration scheme, which is exactly what we do below.
\begin{lem}\label{lem:GenStat}
    Let $D\in \Nat$, let $O\subseteq \R^D$ be a nonempty open set. Let $\mathfrak{C}$ be a cone-structure over $O$ with
    \begin{equation}
        \overline{\NDP}(\mathfrak{C})=\NDP(\mathfrak{C}),
    \end{equation}
    let $(\m,\n)$ be a tame norm-field-pair adapted to $\mathfrak{C}$, let $\tau\in \Cont^1(O)$ be a $\mathfrak{C}$-causal function, let $\widetilde{O}\subseteq O$ be an open set such that
    \begin{equation}\label{eq:GenStat0}
        0<\inf\limits_{x\in \widetilde{O}\cap \NDP(\mathfrak{C})} \m_x(\D_x \tau).
    \end{equation}
    Let $E\subseteq \widetilde{O}$ be an $\mathcal{L}^D$-measurable set with $\mathcal{L}^D(E)\in \R_{>0}$, let $\omega\colon E\to \R^D$ be an $\mathcal{L}^D$-measurable $\mathfrak{C}$-causal field, let $\epsilon\in (0,1)$. Then there exist a compact set $\widebar{K}\subseteq E$ with
    \begin{equation}\label{eq:GenStat00}
        \mathcal{L}^D(\widebar{K})\geq (1-\epsilon)\mathcal{L}^D(E)
    \end{equation}
    and a $\mathfrak{C}$-causal function $\widebar{u}\in \Cont^1(O)$ such that
    \begin{equation}\label{eq:GenStat000}
        \D_x \widebar{u}=\omega_x\qquad \text{for any $x\in \widebar{K}$}.
    \end{equation}
    \begin{proof}
For a start, fix any $\upsilon\in \R_{>0}$ with
\begin{equation}
    \upsilon\leq \inf\limits_{x\in \widetilde{O}\cap \NDP(\mathfrak{C})} \m_x(\D_x \tau),
\end{equation}
which is clearly possible by \eqref{eq:GenStat0}. Then, by the Luzin theorem, we can find a compact set $K_0\subseteq E$ with
        \begin{equation}\label{eq:GenStat1}
        \mathcal{L}^D(K_0)\geq \big(1-\tfrac{\epsilon}{2}\big)\mathcal{L}^D(E)
    \end{equation}
        such that the field $\omega$ is continuous on $K_0$. Next, we put
        \begin{equation}
            \alpha_0\coloneqq 1+8\sup\limits_{x\in K_0}\Big( \tfrac{\n_x(\omega_x)}{\upsilon}+|\omega_x|_{\mathrm{e}}\Big)<+\infty,
        \end{equation}
        the validity of which follows from property $\rm d)$ of $\m$ and assertion $\rm iii)$ in \cref{prop:NFPProp},
        and consider the function $u_0\in \Cont^1(O)$ given by
        \begin{equation}
            u_0\coloneqq \alpha_0 \tau,
        \end{equation}
        with which we clearly have that
        \begin{equation}\label{eq:GenStat2}
            \D_x u_0\in \mathfrak{C}^*_x\qquad \text{for any $x\in O$},
        \end{equation}
        that
        \begin{equation}\label{eq:GenStat3}
            \n_x\Big(\D_x u_0-\omega_x-\alpha_0 \D_x \tau\Big)=\n_x(\omega_x)\leq\frac{\alpha_0}{8}\upsilon\qquad \text{for any $x\in K_0$},
        \end{equation}
        and that
        \begin{equation}\label{eq:GenStat4}
            \Big|\D_x u_0-\omega_x-\alpha_0 \D_x \tau\Big|_{\mathrm{e}}=|\omega_x|_{\mathrm{e}}\leq\frac{\alpha_0}{8}\qquad \text{for any $x\in K_0$}.
        \end{equation}

        Define a sequence $(\alpha_n)_{n\in \Nat}\subseteq \R_{>0}$ by stipulating for each $n\in \Nat$ that
        \begin{equation}\label{eq:GenStat5}
            \alpha_n\coloneqq \frac{\alpha_0}{4^n}
        \end{equation}
        and sequences $(\varepsilon_n)_{n\in \Nat_0}, (\eta_n)_{n\in \Nat_0}\subseteq \R_{>0}$ by stipulating for each $n\in \Nat_0$ that
        \begin{equation}\label{eq:GenStat6}
            \varepsilon_n\coloneqq \frac{\epsilon}{2^{n+3}}, \quad \eta_n\coloneqq \frac{1}{2^{n+1}}.
        \end{equation}

        We now recursively apply \cref{lem:ApproxStep}. More precisely, applying the lemma to $K=K_0$, $u=u_0$, $\alpha=\alpha_0$, $\varepsilon=\varepsilon_0$, $\eta=\eta_0$, we get the corresponding objects $K_1=K'$ and $ w_1=w$, after which we put $u_1\coloneqq u_0+w_1$ and proceed with applying the lemma to $K=K_1$, $u=u_1$, $\alpha=\alpha_1$, $\varepsilon=\varepsilon_1$, $\eta=\eta_1$, after which we keep repeating this ad infinitum. The validity of this procedure is justified by \eqref{eq:GenStat2}, \eqref{eq:GenStat3}, and \eqref{eq:GenStat4} for the initial step and by the very conclusion of the lemma for all the further steps. Thus, we end up with the compact sets $K_n\subseteq K_0$, $n\in \Nat_0$, and the functions $u_n\in \Cont^1(O)$, $n\in \Nat_0$, satisfying the following properties for each $n\in \Nat_0$:
        \begin{gather}
        K_{n+1}\subseteq K_n;\label{eq:GenStat7}\\
        \mathcal{L}^D(K_{n+1})\geq (1-\varepsilon_n)^2\mathcal{L}^D(K_n);\label{eq:GenStat8}\\
        \D_x u_{n+1} \in \mathfrak{C}^*_x\qquad \text{for any $x\in O$};\label{eq:GenStat9}\\
        \Big|\D_x u_{n+1}-\omega_x-\alpha_{n+1}\D_x \tau\Big|_{\mathrm{e}}\leq \frac{\alpha_{n+1}}{8}\qquad \text{for any $x\in K_{n+1}$};\label{eq:GenStat10}\\
        \big|(u_{n+1}-u_n)(x)\big|\leq \eta_n\qquad \text{for any $x\in O$};\label{eq:GenStat11}\\
        \Big|\D_x (u_{n+1}-u_n)\Big|_{\mathrm{e}}\leq \frac{3\alpha_n}{2\varepsilon_n}\Big(1+\sup\limits_{x'\in K_0} \big|\D_{x'}\tau\big|_{\mathrm{e}}\Big)\qquad \text{for any $x\in O$}.\label{eq:GenStat12}
    \end{gather}
    Above, the conditions that are unnecessary for the remaining arguments are omitted.

        We let the set $\widebar{K}$ be given by
        \begin{equation}
            \widebar{K}\coloneqq \bigcap\limits_{n\in \Nat_0} K_n,
        \end{equation}
        which can be seen to be a compact subset of $E$. By
        \eqref{eq:GenStat7} and \eqref{eq:GenStat8}, we also clearly have for each $n'\in \Nat_0$ that
        \begin{equation}
            \mathcal{L}^D\big(K_{n'}\backslash K_{n'+1}\big)\leq \big(1-(1-\varepsilon_{n'})^2\big) \mathcal{L}^D(K_{n'})\leq 2\varepsilon_{n'}\mathcal{L}^D(K_0),
        \end{equation}
        which, after summing up these inequalities up to a given index, implies for each $n\in \Nat_0$, in light of \eqref{eq:GenStat6}, that
        \begin{equation}
            \mathcal{L}^D(K_{n+1})\geq \bigg(1-\sum\limits_{n'
            =0}^n 2\varepsilon_{n'}\bigg)\mathcal{L}^D(K_0)\geq \big(1-\tfrac{\epsilon}{2}\big)\mathcal{L}^D(K_0).
        \end{equation}
        This, together with \eqref{eq:GenStat1}, allows us to write that
        \begin{equation}
            \mathcal{L}^D(\widebar{K})=\lim\limits_{n\to +\infty} \mathcal{L}^D(K_n)\geq \big(1-\tfrac{\epsilon}{2}\big)\mathcal{L}^D(K_0)\geq (1-\epsilon)\mathcal{L}^D(E),
        \end{equation}
        which is exactly the desired inequality in \eqref{eq:GenStat00}.

        We now look at the series
        \begin{equation}\label{eq:GenStat13}
            \sum\limits_{n=0}^{+ \infty} (u_{n+1}-u_n).
        \end{equation}
        By \eqref{eq:GenStat6} and \eqref{eq:GenStat11}, it converges uniformly on $O$, so let $w\colon O\to \R$ be the corresponding limit continuous function. At the same time, the series
         \begin{equation}
            \sum\limits_{n=0}^{+ \infty} (\D u_{n+1}-\D u_n),
        \end{equation}
        which is obviously obtained by the formal differentiation of the series in \eqref{eq:GenStat13}, can be verified, with the use of \eqref{eq:GenStat5}, \eqref{eq:GenStat6}, and \eqref{eq:GenStat12}, to converge uniformly on $O$. This implies, in particular, that $w\in \Cont^1(O)$ with
        \begin{equation}\label{eq:GenStat14}
            \D_x w=\lim\limits_{n\to+\infty}\sum\limits_{n'=0}^{n} \big(\D_x u_{n'+1}-\D_x u_{n'}\big)\qquad \text{for any $x\in O$}.
        \end{equation}

        We let the function $\widebar{u}\in \Cont^1(O)$ be given by
        \begin{equation}
            \widebar{u}\coloneqq u_0+w.
        \end{equation}
        From \eqref{eq:GenStat14} it immediately follows that
        \begin{equation}\label{eq:GenStat15}
            \D_x\widebar{u}=\lim\limits_{n\to +\infty} \D_x u_n\qquad \text{for any $x\in O$}.
        \end{equation}
We claim that the function $\widebar{u}$ is $\mathfrak{C}$-causal. Indeed, given any $x\in O$, since the set $\mathfrak{C}^*_x$ is closed and since $\D_x u_n\in \mathfrak{C}^*_x$ for each $n\in \Nat_0$ by \eqref{eq:GenStat2} and \eqref{eq:GenStat9}, we easily get that $\D_x \widebar{u}\in \mathfrak{C}^*_x$.

        It remains to verify that the fields $\D \widebar{u}$ and $\omega$ coincide on $\widebar{K}$. Indeed, pick $x\in \widebar{K}$, so that $x\in K_n$ for each $n\in \Nat_0$. By \eqref{eq:GenStat10}, we get easily that
        \begin{equation}
            \big|\D_x u_n-\omega_x\big|_{\mathrm{e}}\leq \alpha_n\Big(1+\big|\D_x\tau\big|_{\mathrm{e}}\Big)\qquad \text{for each $n\in \Nat$},
        \end{equation}
        which, by \eqref{eq:GenStat5}, clearly implies that
        \begin{equation}
            \omega_x=\lim\limits_{n\to +\infty} \D_x u_n,
        \end{equation}
        which, in combination with \eqref{eq:GenStat15}, gives us that
        \begin{equation}
            \D_x \widebar{u}=\omega_x,
        \end{equation}
        as desired. Due to the arbitrariness of $x$, we indeed deduce the validity of \eqref{eq:GenStat000}.

        The proof is complete.
    \end{proof}
\end{lem}

We conclude our exposition with a theorem that forms a condensed version of \cref{lem:GenStat}. In combination with \cref{prop:ProdStrAdmEx} and \cref{lem:SufCondAdm}, it definitely implies \cref{theo:CausAlbTh}. At the same time, in light of \cref{rem:ClCausAlbTh} and \cref{prop:DegCStrAdm}, it entails also \cref{theo:AlbTh}. Thus, this result encompasses both variations of the Alberti theorem at once.
\begin{theo}\label{theo:GenCausAlb}
    Let $D\in \Nat$, let $O\subseteq \R^D$ be an open set, let $\mathfrak{C}$ be an admissible cone-structure over $O$. Let $E\subseteq O$ be an $\mathcal{L}^D$-measurable set with $\mathcal{L}^D(E)<+\infty$, let $\omega\colon E\to \R^D$ be an $\mathcal{L}^D$-measurable $\mathfrak{C}$-causal field, let $\epsilon\in (0,1)$. Then there exist a compact set $K\subseteq E$ with
    \begin{equation}
        \mathcal{L}^D(K)\geq (1-\epsilon)\mathcal{L}^D(E)
    \end{equation}
    and a $\mathfrak{C}$-causal function $u\in \Cont^1(O)$ such that
    \begin{equation}
        \D_x u=\omega_x\qquad \text{for any $x\in K$}.
    \end{equation}
    \begin{proof}
        The case $\mathcal{L}^D(E)=0$ is trivial. The opposite case follows essentially immediately from the premise via \cref{def:AdmCS} and \cref{lem:GenStat}.
    \end{proof}
\end{theo}

\printbibliography
\end{document}